\documentclass[aps,pre,twocolumn,superscriptaddress,nofootinbib]{revtex4-2}
\usepackage{amsmath,amssymb}
\usepackage{graphicx}
\usepackage[colorlinks=true,linkcolor=blue,citecolor=blue,urlcolor=blue]{hyperref}

\newcommand{\K}{\mathcal{K}}
\DeclareMathOperator{\Real}{Re} 

\begin{document}

\title{Transparent boundary conditions for the convection--diffusion equation on metric graphs}

\author{Jasur Matrasulov}
\affiliation{EMU University, Bunyodkor Ave. 42a, Tashkent 100100, Uzbekistan}

\author{Jambul Yusupov}
\affiliation{Kimyo International University in Tashkent, Shota Rustaveli Str. 156, Tashkent 100121, Uzbekistan}

\author{Matthias Ehrhardt}
\affiliation{Applied and Computational Mathematics, University of Wuppertal, Gau{\ss}strasse 20, 42119 Wuppertal, Germany}

\begin{abstract}
We study transparent boundary conditions (TBCs) for the time-dependent convection--diffusion--reaction equation in branched, quasi-one-dimensional domains modeled as metric star graphs. 
We derive the conditions under which a graph vertex is completely transparent by combining the classical TBC for parabolic equations with the theory of partial differential equations (PDEs) on networks. 
This allows a solute or temperature pulse to pass through the junction without any backflow into the incoming branch.
These results are then extended to weighted vertex conditions and arbitrary star graphs. 
A Crank--Nicolson finite-difference method confirms reflectionless transport and reproduces the predicted reflection coefficient.
\end{abstract}

\maketitle

\section{Introduction}
A solute or heat carried by a moving fluid spreads according to the convection--diffusion equation.
If the transported quantity is consumed by a reaction or lost to the surroundings, a decay term must be added.
Fluids are often confined to networks of narrow channels, such as river systems, vascular trees, pipe networks, the pore spaces of rocks, and microfluidic chip channels. 
When the channels are long compared to their width, transport along each channel is effectively one-dimensional. The diffusivity is generally an effective one that depends on the channel's width and the flow~\cite{Taylor1953,Aris1956}. 
This leads to a partial differential equation (PDE) on a metric graph, where each channel is represented by a bond and the bonds are coupled at the vertices by conditions expressing concentration continuity and mass conservation~\cite{Below1988,Mugnolo2014,Dorn2010,Egger2020}.

This paper discusses how a junction in a network affects a signal passing through it. 
When a pulse arrives at a branching point, it is generally partially redirected into the channel from which it came because the outgoing channels, taken together, do not behave as a continuation of the incoming channel. 
In microfluidic devices, where pulses of solute must be distributed, mixed, and separated in a controlled manner~\cite{Squires2005}, such backflow broadens the pulse and degrades the resolution. In environmental and biomedical applications, backflow determines whether a junction retains a pollutant or drug or allows it to pass. 
Therefore, it is of interest to know under which conditions a junction does not reflect at all so that the signal in the incoming channel evolves as if the channel extended to infinity. We call such a vertex \emph{transparent}.

PDEs on metric graphs are widely used to describe waves~\cite{Kottos1999,Hul2004,Kuchment2004,Gnutzmann2006,Exner2015,Exner1988,Kostrykin1999,Noja2015,Adami2016,Kairzhan2018,Babajanov2018,Yusupov2020CP,Matrasulov2020} and diffusion~\cite{Grebenkov2005,Agliari2008,Agliari2009,Agliari2014,Grebenkov2018,Peng2019} in branched structures.
Regarding the convection--diffusion equation on networks, available results primarily address well-posedness and semigroup theory~\cite{Below1988,Mugnolo2014,Dorn2010} and transport limits and their numerical approximation~\cite{Egger2020}.
Transparent vertices were introduced in Ref.~\cite{Yusupov2019} for the Schrödinger equation. 
In that study, the vertex conditions were chosen to be equivalent to the \emph{transparent boundary condition (TBC)} of an infinite line so that a wave packet would cross the vertex without reflection. 
This approach has been extended to the Dirac equation~\cite{Yusupov2020}, and TBCs have been derived for the sine-Gordon equation on a line~\cite{Sabirov2020}.
Recently, transparent vertices were constructed for the heat equation~\cite{Matrasulov2026}. 
In the latter case, transparency was found to be equivalent to a sum rule for the square roots of the thermal diffusivities of the bonds.

TBCs were originally developed for the numerical solution of evolution equations on unbounded domains. 
In these cases, the computational domain must be truncated so that no reflections arise at the artificial boundary. 
The exact TBC for the convection--diffusion equation was derived using the Laplace transformation and was discretized without introducing reflections in Refs.~\cite{EhrhardtThesis,Ehrhardt1997}.
See also Refs.~\cite{Halpern1986,Halpern1995,Loheac1991,Dubach1996} for absorbing and artificial boundary conditions, and Ref.~\cite{Antoine2008}for a review of TBC techniques. 
Compared to the heat equation, the TBC of the convection--diffusion equation contains an additional local term proportional to the velocity. Its memory kernel is exponentially damped at a rate contributed to by convection, diffusion, and reaction.

Here, we extend the concept of a transparent vertex to the convection-diffusion-reaction equation. 
For a star graph with one incoming bond and several outgoing bonds, we derive the necessary and sufficient conditions for the vertex to be transparent, given by the coefficients of the bonds. 
Both TBC modifications leave their mark on these conditions.
The sum rule known from the heat equation is supplemented by sum rules for velocities and by the requirement that the damping rate of the memory kernel be the same on all bonds. 
We also find that a vertex that violates these conditions reflects with a coefficient depending on the Laplace variable. 
For the heat equation, however, the reflection coefficient is constant.
We discuss weighted vertex conditions, star graphs with an arbitrary number of bonds, and trees, and we compare the analytical results with numerical solutions.

The paper is organized as follows. 
In Sec.~\ref{sec:line} we review the TBC for the convection--diffusion equation on a line.
In Sec.~\ref{sec:star} we derive the transparency conditions for a star graph, compute the reflection coefficient of the vertex, address weighted vertex conditions, and explain the origin of the conditions via reduction to the heat equation.
 Sec.~\ref{sec:num} presents numerical results obtained with a Crank--Nicolson finite-difference scheme.
 Sec.~\ref{sec:summary} contains a summary.

\section{Transparent boundary condition on a line}\label{sec:line}
We start from the convection--diffusion--reaction equation on the real line,
\begin{equation}\label{eq:cde}
 \frac{\partial u}{\partial t}+v\frac{\partial u}{\partial x}= \kappa^2\frac{\partial^2u}{\partial x^2}-c\,u,
 \quad -\infty<x<\infty,\ t>0,
\end{equation}
where $\kappa^2$ is the diffusivity ($\kappa>0$), $v$ the constant convection velocity and $c\ge0$ a decay rate. 
In conservation form Eq.~\eqref{eq:cde} reads $\partial_tu+\partial_xJ=-c\,u$ with the \emph{flux}
\begin{equation}\label{eq:flux}
   J = -\kappa^2 \frac{\partial u}{\partial x}+v\,u .
\end{equation}
For the \emph{Gaussian initial profile}
\begin{equation}\label{eq:gauss}
   u(x,0) = u_0\exp\Bigl(-\frac{(x-x_0)^2}{2\sigma^2}\Bigr)
\end{equation}
the explicit solution is given by 
\begin{equation}\label{eq:free}
 u_f(x,t) = \frac{u_0\,\sigma}{\sqrt{\sigma^2+2\kappa^2t}}
 \exp\Bigr(-\frac{(x-x_0-vt)^2}{2(\sigma^2+2\kappa^2t)}-c\,t\Bigr),
\end{equation}
a Gaussian that drifts with the velocity $v$ while it spreads and decays.
We refer to the solution on the whole line as the \emph{free-line solution}.
It is the reference with which the solutions on the graph will be compared later.

The TBC at $x=0$ is obtained as follows~\cite{EhrhardtThesis, Ehrhardt1997}. 
Suppose that the initial data vanish for the exterior domain $x>0$ and that the computation is to be restricted to the interior domain $x<0$ (otherwise Ref.~\cite{Ehrhardt2008} provides a strategy for non-compact initial data). 
On the exterior domain $x>0$ the Laplace transform
\begin{equation*}
 \tilde{u}(x,s) = \int_0^\infty u(x,t)\,\mathrm{e}^{-st}\,dt
\end{equation*}
turns Eq.~\eqref{eq:cde} into the ordinary differential equation
\begin{equation}\label{eq:ode}
 \kappa^2\frac{d^2\tilde{u}}{dx^2}-v\frac{d\tilde{u}}{dx} -(s+c)\,\tilde{u}=0,\qquad x>0,
\end{equation}
whose characteristic roots are
\begin{equation}\label{eq:roots}
 \mu^\pm(s)=\frac{v}{2\kappa^2}\pm\frac{\sqrt{s+\eta}}{\kappa},\qquad
 \eta=\frac{v^2}{4\kappa^2}+c .
\end{equation}
Here, the square root is taken with positive real part. 
Since $\Real\sqrt{s+\eta}>\sqrt\eta\ge|v|/(2\kappa)$ for $\Real\,s>0$, we have $\Real\,\mu^+>0>\Real\,\mu^-$ irrespective of the sign of $v$. 
The solution that remains bounded for $x\to\infty$ is therefore $\tilde{u}(x,s) = \tilde{u}(0,s)\,\mathrm{e}^{\mu^-(s)x}$, and its derivative at
$x=0$ yields the \emph{Dirichlet-to-Neumann (DtN) relation}
\begin{equation}\label{eq:dtn}
 \frac{d\tilde{u}}{dx}(0,s)=\Big(\frac{v}{2\kappa^2}-\frac{\sqrt{s+\eta}}{\kappa}\Big)\tilde{u}(0,s).
\end{equation}
To return to the time domain we introduce the operator
\begin{equation}\label{eq:K}
 (\K_\eta g)(t) = \frac{1}{\sqrt\pi} \int_0^t \frac{\mathrm{e}^{-\eta(t-\tau)}}{\sqrt{t-\tau}}
 \Bigl( \frac{dg}{d\tau}(\tau)+\eta\,g(\tau) \Bigr)\,d\tau ,
\end{equation}
which has the Laplace symbol $\sqrt{s+\eta}$ for functions with $g(0)=0$.
In Ref.~\cite{EhrhardtThesis} it is written in the equivalent form $\pi^{-1/2} \mathrm{e}^{-\eta t}\frac{d}{dt}\int_0^t g(\tau)\,\mathrm{e}^{\eta\tau}(t-\tau)^{-1/2}\,d\tau$. 
The TBC at $x=0$ for the interior domain $x<0$ then reads
\begin{equation}\label{eq:tbc}
  \frac{\partial u}{\partial x}(0,t) = \frac{v}{2\kappa^2}\,u(0,t)-\frac{1}{\kappa} \bigl(\K_\eta u(0,\cdot)\bigr)(t),
\end{equation}
or, in terms of the flux~\eqref{eq:flux},
\begin{equation}\label{eq:tbcJ}
  J(0,t) = \frac{v}{2}\,u(0,t)+\kappa\,\big(\K_\eta u(0,\cdot)\big)(t).
\end{equation}
At a left boundary, i.e., for an exterior domain $x<0$, the bounded solution is $\mathrm{e}^{\mu^+x}$ and the nonlocal terms in
Eqs.~\eqref{eq:tbc} and \eqref{eq:tbcJ} change sign.

For $v=c=0$ the rate $\eta$ vanishes, $\K_0$ is the Caputo derivative of order $1/2$, and Eq.~\eqref{eq:tbc} is the familiar TBC of the heat equation~\cite{Matrasulov2026}. 
Convection and reaction modify it in two ways: 
by the local term proportional to $v$, and by the factor $\mathrm{e}^{-\eta(t-\tau)}$ that damps the memory kernel. 
The damping rate $\eta$ is the decay rate $c$ increased by $v^2/(4\kappa^2)$, the inverse of the time after which convection dominates over
diffusion.
As we shall see, each of the two modifications gives rise to a transparency condition of its own.

\section{Extension to a star graph}\label{sec:star}
We now consider a star graph with three semi-infinite bonds $b_j$, $j=1,2,3$, that meet at a single vertex. 
The vertex is located at $x=0$ on every bond.
The coordinate on $b_1\sim(-\infty,0]$ runs toward the vertex, and those on $b_{2,3}\sim[0,+\infty)$ run away from it.
With this orientation positive velocities describe a flow that enters through $b_1$ and leaves through $b_2$ and $b_3$, and we call $b_1$ the incoming bond and $b_{2,3}$ the outgoing bonds.
On each bond the concentration (or temperature) $u_j(x,t)$ satisfies
\begin{equation}\label{eq:cdej}
 \frac{\partial u_j}{\partial t}+v_j\frac{\partial u_j}{\partial x} = \kappa_j^2\frac{\partial^2u_j}{\partial x^2}-c_j\,u_j,
 \qquad x\in b_j,\ t>0,
\end{equation}
with $\kappa_j>0$ and $c_j\ge0$. As in Sec.~\ref{sec:line} we write $J_j=-\kappa_j^2\partial_xu_j+v_ju_j$ and
$\eta_j=v_j^2/(4\kappa_j^2)+c_j$.

At the vertex we require \emph{continuity},
\begin{equation}\label{eq:cont}
 u_1(0,t)=u_2(0,t)=u_3(0,t),
\end{equation}
and the \emph{Kirchhoff rule for the flux},
\begin{equation}\label{eq:kirch}
 J_1(0,t)=J_2(0,t)+J_3(0,t),
\end{equation}
which states that the mass arriving through $b_1$ leaves through $b_2$ and $b_3$.
In view of Eq.~\eqref{eq:cont} the Kirchhoff rule can also be written as
\begin{equation}\label{eq:kirch2}
   \kappa_1^2 \frac{\partial u_1}{\partial x} - \kappa_2^2\frac{\partial u_2}{\partial x}- \kappa_3^2 \frac{\partial u_3}{\partial x}
 = (v_1-v_2-v_3)\,u_1\Big|_{x=0}.
\end{equation}
Equation~\eqref{eq:kirch} presupposes that all bonds have the same cross-section. Bonds with different cross-sections are considered at the end of Sec.~\ref{sec:sumrules}.

The initial data are placed on the incoming bond, $u_1(x,0)=f(x)$ with $f$ vanishing in a neighborhood of the vertex, while the outgoing bonds are initially empty, $u_{2,3}(x,0)=0$. 
We call the vertex transparent if the solution on $b_1$ coincides with the free-line solution $u_f$ for the parameters of $b_1$ and the initial data $f$, continued by zero to $x>0$. 
The incoming bond then does not notice that it ends at a vertex.

\subsection{Derivation of the transparency conditions}\label{sec:sumrules}
Since the outgoing bonds are initially empty, they can be eliminated in the same way as the exterior domain in Sec.~\ref{sec:line}. 
The bounded solutions of Eq.~\eqref{eq:cdej} on $b_{2,3}$ are
$\tilde{u}_{2,3}(x,s) = \tilde{u}_{2,3}(0,s)\,\mathrm{e}^{\mu_{2,3}^-(s)x}$, where $\mu_j^\pm$ denote the roots~\eqref{eq:roots}
with the parameters of $b_j$, and the corresponding fluxes at the vertex are
\begin{equation}\label{eq:extflux}
 \tilde{J}_{2,3}(0,s) = \Bigl(\frac{v_{2,3}}{2}+\kappa_{2,3}\sqrt{s+\eta_{2,3}}\Bigr)\,\tilde{u}_{2,3}(0,s).
\end{equation}
We abbreviate $W_j(s)=\kappa_j\sqrt{s+\eta_j}$. 
Inserting the fluxes~\eqref{eq:extflux} into the Kirchhoff rule~\eqref{eq:kirch} and using the continuity condition~\eqref{eq:cont}, we obtain
\begin{equation}\label{eq:effL}
 \tilde{J}_1(0,s) = \Bigl[ \frac{v_2+v_3}{2}+W_2(s)+W_3(s) \Bigr] \tilde{u}_1(0,s),
\end{equation}
or, in the time domain,
\begin{multline}\label{eq:efft}
 J_1(0,t)=\frac{v_2+v_3}{2}\,u_1(0,t)\\
 +\kappa_2\big(\K_{\eta_2}u_1(0,\cdot)\big)(t)+\kappa_3\big(\K_{\eta_3}u_1(0,\cdot)\big)(t).
\end{multline}
This is the boundary condition that the outgoing bonds impose on the incoming bond. It is exact, so that the problem on the graph is equivalent to a problem on the bond $b_1$ alone.

The vertex is transparent if Eq.~\eqref{eq:efft} cannot be distinguished from the TBC~\eqref{eq:tbcJ} of a homogeneous line with the parameters of $b_1$, that is, if the Laplace symbols of the two boundary operators coincide,
\begin{equation}\label{eq:symbols}
   \frac{v_1}{2}+W_1(s) = \frac{v_2+v_3}{2}+W_2(s)+W_3(s) .
\end{equation}
This is the case for all $s$ if
\begin{subequations}\label{eq:sumrules}
\begin{align}
 \kappa_1&=\kappa_2+\kappa_3, \label{eq:sr1}\\
 v_1&=v_2+v_3, \label{eq:sr2}\\
 \frac{v_1^2}{4\kappa_1^2}+c_1&=\frac{v_2^2}{4\kappa_2^2}+c_2=\frac{v_3^2}{4\kappa_3^2}+c_3 . \label{eq:sr3}
\end{align}
\end{subequations}
Condition~\eqref{eq:sr1} is the sum rule for the square roots of the diffusivities found for the heat equation~\cite{Matrasulov2026}. 
It is now accompanied by a sum rule for the velocities and by the requirement
$\eta_1=\eta_2=\eta_3$, i.e., that the memory kernels be damped at the same rate on all bonds.

The conditions~\eqref{eq:sumrules} are sufficient. 
Under them Eq.~\eqref{eq:efft} is the TBC~\eqref{eq:tbcJ} of $b_1$, which is satisfied by the restriction of $u_f$ to $x<0$, and since the problem on $b_1$ closed by this boundary condition has a unique solution~\cite{EhrhardtThesis}, $u_1=u_f$. 
The conditions are also necessary. If the vertex is transparent, $u_1=u_f$ satisfies both Eq.~\eqref{eq:effL} and the Laplace transform of Eq.~\eqref{eq:tbcJ}, and since $\tilde{u}_f(0,s)$ is analytic for $\Real\,s>0$ and does not vanish identically unless $f\equiv0$,
Eq.~\eqref{eq:symbols} must hold for all $\Real\,s>0$.
Expanding $\sqrt{s+\eta}=s^{1/2}+\frac{\eta}{2}s^{-1/2}-\frac{\eta^2}{8}s^{-3/2} +O(s^{-5/2})$ for large $s$ and comparing the coefficients of $s^{1/2}$, $s^0$, $s^{-1/2}$ and $s^{-3/2}$, we recover Eqs.~\eqref{eq:sr1} and \eqref{eq:sr2} and find in addition $\kappa_1\eta_1 = \kappa_2\eta_2+\kappa_3\eta_3$ and $\kappa_1\eta_1^2 = \kappa_2\eta_2^2+\kappa_3\eta_3^2$.
Together with Eq.~\eqref{eq:sr1} these two relations give
\begin{equation}\label{eq:etaid}
     \kappa_2(\eta_2-\eta_1)^2+\kappa_3(\eta_3-\eta_1)^2=0,
\end{equation}
and Eq.~\eqref{eq:sr3} follows because $\kappa_{2,3}>0$.

Without reactions, $c_j=0$, condition~\eqref{eq:sr3} requires $|v_j|/\kappa_j$ to be the same on all bonds, which means that all bonds have the same crossover time $4\kappa_j^2/v_j^2$ between diffusion- and convection-dominated transport. 
Combined with Eqs.~\eqref{eq:sr1} and \eqref{eq:sr2} this leaves $\kappa_1=\kappa_2+\kappa_3$ and $v_j=\beta\kappa_j$ with a common constant $\beta$ of either sign, and the velocity sum rule is then a consequence of the diffusive one.
Decay terms relax the proportionality between $v_j$ and $\kappa_j$, but only to a limited extent, because Eqs.~\eqref{eq:sumrules} imply
\begin{equation}\label{eq:decay}
 \kappa_1c_1-\kappa_2c_2-\kappa_3c_3 = \frac{(\kappa_3v_2-\kappa_2v_3)^2}{4\kappa_1\kappa_2\kappa_3}.
\end{equation}
Different ratios $v_2/\kappa_2\neq v_3/\kappa_3$ on the outgoing bonds thus have to be compensated by a decay on the
incoming bond. If the incoming bond is free of reactions, $c_1=0$, then necessarily $c_2=c_3=0$ and $v_j=\beta\kappa_j$.

The velocity sum rule has a direct physical meaning. If the scalar is carried by an incompressible fluid through channels of equal cross-section, conservation of the volume flux at the junction is just $v_1=v_2+v_3$. 
For channels with cross-sections $A_j$ the mass balance at the vertex reads $A_1J_1=A_2J_2+A_3J_3$.
The derivation given above remains valid if $\kappa_j$ and $v_j$ in the symbols are replaced by $A_j\kappa_j$ and $A_jv_j$, the rates $\eta_j$ being unchanged, and the transparency conditions become
\begin{gather}
 A_1\kappa_1=A_2\kappa_2+A_3\kappa_3,\qquad A_1v_1=A_2v_2+A_3v_3,\nonumber\\
 \eta_1=\eta_2=\eta_3 .\label{eq:areas}
\end{gather}
The second relation is again the continuity equation of the carrier flow. 
In a flow network the convective part of the transparency conditions is therefore satisfied automatically, and only the diffusive sum rule and the equality of the rates $\eta_j$ have to be arranged by the design of the junction. 
For example, if the diffusivity and the decay rate are the same in all channels, Eqs.~\eqref{eq:areas} reduce to $A_1=A_2+A_3$ and $v_1=v_2=v_3$: 
a junction that preserves both the total cross-section and the flow velocity is transparent.

\subsection{Reflection coefficient at the vertex}\label{sec:refl}
If the conditions~\eqref{eq:sumrules} are violated, part of the signal is reflected. To quantify the reflection we note that between the support of $f$ and the vertex the Laplace transform of $u_1$ is a superposition of two exponentials,
\begin{equation}\label{eq:AB}
  \tilde{u}_1(x,s) = A(s)\,\mathrm{e}^{\mu_1^-(s)x} + B(s)\,\mathrm{e}^{\mu_1^+(s)x}.
\end{equation}
The first term is the transform of the free-line solution $u_f$, i.e., of the incident signal, and the second term describes the signal reflected by the vertex.
We define the reflection coefficient as $r(s) = B(s)/A(s)$. 
On the outgoing bonds we have, as before, $\tilde{u}_{2,3}(x,s) = C_{2,3}(s)\,\mathrm{e}^{\mu^-_{2,3}(s)x}$, and continuity requires $C_2=C_3=A(1+r)$. 
The exponentials $\mathrm{e}^{\mu^\mp x}$ carry the fluxes $\frac{v}{2}\pm\kappa\sqrt{s+\eta}$ at $x=0$, so that
\begin{equation}\label{eq:fluxAB}
    \begin{split}
         \tilde{J}_1(0,s) &= A\Big[\frac{v_1}{2}(1+r)+W_1(1-r)\Big],\\
 \tilde{J}_{2,3}(0,s) &= A(1+r)\Big[\frac{v_{2,3}}{2}+W_{2,3}\Big],
    \end{split}
\end{equation}
with $W_j(s)$ as defined in Sec.~\ref{sec:sumrules}. 
The Kirchhoff rule~\eqref{eq:kirch} then yields
\begin{equation}\label{eq:r}
 r(s) = \frac{W_1(s)-W_2(s)-W_3(s)-\frac{1}{2}\Delta v}{W_1(s)+W_2(s)+W_3(s)+\frac{1}{2}\Delta v},
\end{equation}
with $\Delta v=v_2+v_3-v_1$.
The numerator is the difference of the two sides of Eq.~\eqref{eq:symbols}.
Hence $r(s)\equiv0$ if and only if the conditions~\eqref{eq:sumrules} hold, which is a second derivation of these conditions.

For $v_j=c_j=0$ the factor $\sqrt{s}$ cancels and Eq.~\eqref{eq:r} reduces to the constant reflection coefficient $r=(\kappa_1-\kappa_2-\kappa_3)/(\kappa_1+\kappa_2+\kappa_3)$ of the heat equation~\cite{Matrasulov2026}. 
In the presence of convection or reaction $r$ depends on $s$. 
The reflected signal is then no longer proportional to the incident one, and the strength of the reflection changes in the course of time. 
At short times, $s\to\infty$, only the diffusive mismatch matters,
\begin{equation}\label{eq:rinf}
   r(s)\to r_\infty = \frac{\kappa_1-\kappa_2-\kappa_3}{\kappa_1+\kappa_2+\kappa_3},
\end{equation}
whereas the mismatch of the velocities and of the rates $\eta_j$ makes itself felt at later times. 
In the opposite limit $s\to0$, which governs the time-integrated signals, Eq.~\eqref{eq:r} gives $r(0)=(v_1-v_2-v_3)/(v_2+v_3)$ for $c_j=0$ and $v_j>0$, independently of the diffusivities.

Setting $x=0$ in Eq.~\eqref{eq:AB} and using $A(s)=\tilde{u}_f(0,s)$, we find for the vertex value
\begin{equation}\label{eq:vertexratio}
 \tilde{u}_1(0,s) = \bigl[1+r(s)\bigr]\,\tilde{u}_f(0,s).
\end{equation}
For the heat equation this is the relation $u_1(0,t)=(1+r)\,u_f(0,t)$ between the vertex values themselves. 
Here it holds only in the Laplace domain and corresponds to a convolution in time.
In Sec.~\ref{sec:num} we use Eq.~\eqref{eq:vertexratio} to extract $r(s)$ from numerical solutions.

\subsection{Weighted vertex conditions and general star graphs}\label{sec:weighted}
As in the case of quantum graphs~\cite{Yusupov2019,Yusupov2020}, the vertex conditions can be generalized by introducing weights. 
Consider a star graph with one incoming bond $b_1$ and $N-1$ outgoing bonds $b_2,\dots,b_N$, and impose
\begin{align}
 &\alpha_1u_1(0,t) = \alpha_2u_2(0,t)= \dots =\alpha_Nu_N(0,t),\label{eq:wcont}\\
 &\frac{1}{\alpha_1}J_1(0,t)=\sum_{j=2}^N \frac{1}{\alpha_j}J_j(0,t)\label{eq:wkirch}
\end{align}
with real nonzero constants $\alpha_j$. For $N=3$ and $\alpha_j=1$ these are Eqs.~\eqref{eq:cont} and \eqref{eq:kirch}. 
Since now $\tilde{u}_j(0,s)=(\alpha_1/\alpha_j)\,\tilde{u}_1(0,s)$, the steps leading to Eq.~\eqref{eq:effL} give
\begin{equation}\label{eq:weffL}
 \tilde{J}_1(0,s)=\alpha_1^2\sum_{j=2}^N\frac{1}{\alpha_j^2}\Big[\frac{v_j}{2}+W_j(s)\Big]\tilde{u}_1(0,s),
\end{equation}
and the argument of Sec.~\ref{sec:sumrules}, which only requires the coefficients $\kappa_j/\alpha_j^2$ to be positive, shows that the vertex is transparent if and only if
\begin{equation}\label{eq:wsumrules}
    \begin{split}
   \sum_{j=2}^N \frac{\kappa_j}{\alpha_j^2} = \frac{\kappa_1}{\alpha_1^2},\qquad
 \sum_{j=2}^N \frac{v_j}{\alpha_j^2} = \frac{v_1}{\alpha_1^2},\\
 \eta_j=\eta_1\quad (j=2,\dots,N).        
    \end{split}
\end{equation}
Four remarks are in order.

(i) If all bonds have the same parameters $\kappa$, $v$ and $c$, the conditions~\eqref{eq:wsumrules} reduce to
\begin{equation}\label{eq:alphas}
    \sum_{j=2}^N \frac{1}{\alpha_j^2} = \frac{1}{\alpha_1^2},
\end{equation}
which is the condition known from transparent quantum graphs~\cite{Yusupov2019}. 
The outgoing bonds then carry
rescaled copies of the free-line solution, $u_j(x,t)=(\alpha_1/\alpha_j)\,u_f(x,t)$ for $x\ge0$.

(ii) If only the diffusive part of the flux is balanced at the vertex, $\alpha_1^{-1} \kappa_1^2\partial_xu_1 = \sum_{j\ge2} \alpha_j^{-1} \kappa_j^2\partial_x u_j$, the same calculation leads again to the conditions~\eqref{eq:wsumrules}. 
This rule differs from Eq.~\ref{eq:wkirch} by the term
$\alpha_1 \bigl( v_1/\alpha_1^2-\sum_{j\ge2}v_j/\alpha_j^2 \bigr)u_1(0,t)$, which vanishes when the second of the conditions~\eqref{eq:wsumrules} holds.

(iii) Transparency is directional. 
For a pulse that arrives along another bond, say $b_2$, the leading terms $\kappa_j\sqrt{s}$ of the symbols give the first of the conditions~\eqref{eq:wsumrules} with the roles of $b_1$ and $b_2$ interchanged, whatever the direction of the flow.
Adding the two relations yields $\sum_{j\ge3} \kappa_j/\alpha_j^2=0$, which is impossible for $N\ge3$. 
A vertex with three or more bonds can be transparent for one incoming bond only.

(iv) An outgoing bond of finite length that ends at a vertex which is transparent for it acts on its initial vertex exactly like a semi-infinite bond. 
On a tree graph the conditions~\eqref{eq:wsumrules} can therefore be imposed vertex
by vertex, and the rate $\eta_j$ is then the same on all bonds of the tree.

\begin{figure}[t]
\centering
\includegraphics[width=\columnwidth]{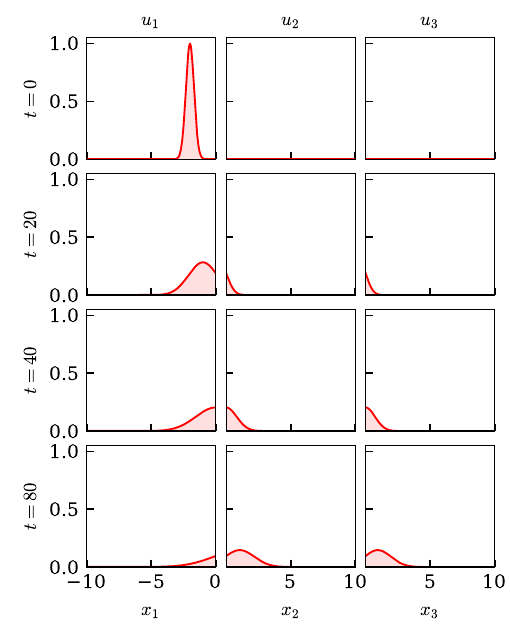}
\caption{Evolution of the concentration profile on the star graph for a transparent vertex, case (A) of Sec.~\ref{sec:num}: $\kappa_1=0.169$, $\kappa_2=0.089$, $\kappa_3=0.08$, $v_j=\beta\kappa_j$ with $\beta=0.05/0.169$, and $c_j=0$, so that all conditions~\eqref{eq:sumrules} hold.
The left, middle and right columns show the profiles on bonds~1, 2 and 3.}
\label{fig:evoA}
\end{figure}

\begin{figure}[t]
\centering
\includegraphics[width=\columnwidth]{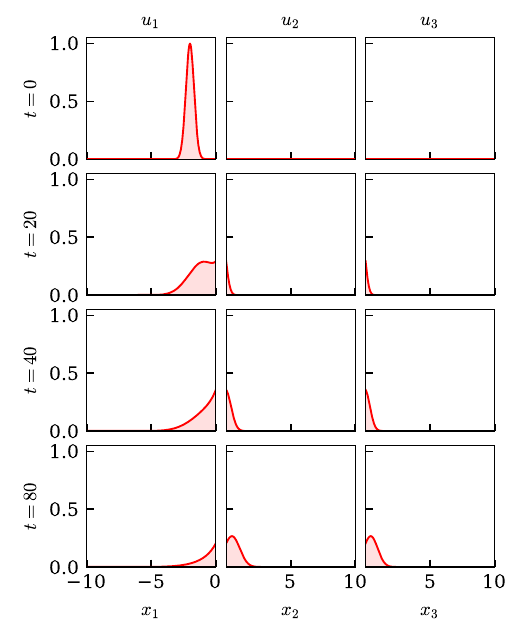}
\caption{Evolution of the concentration profile when the sum rules~\eqref{eq:sr1} and \eqref{eq:sr2} are broken,  
case (B): same incoming bond and initial data as in Fig.~\ref{fig:evoA}, but $\kappa_2=0.045$, $\kappa_3=0.04$ and $v_j = \beta\kappa_j$ ($r_\infty\approx0.33$).
The left, middle and right columns show the profiles on bonds~1, 2 and 3.}
\label{fig:evoB}
\end{figure}

\subsection{Reduction to the heat equation and energy balance}\label{sec:gauge}
The origin of the three conditions is seen most easily from the substitution
\begin{equation}\label{eq:gauge}
 u_j(x,t)=\exp\Bigl(\frac{v_j}{2\kappa_j^2}\,x-\eta_j t \Bigr)\,w_j(x,t),
\end{equation}
which transforms Eq.~\eqref{eq:cdej} into the heat equation $\partial_tw_j = \kappa_j^2 \partial_x^2w_j$. 
At the vertex the spatial factor equals one, and the continuity condition~\eqref{eq:cont} becomes $\mathrm{e}^{-\eta_1 t} w_1(0,t) = \mathrm{e}^{-\eta_j t} w_j(0,t)$. 
Unless $\eta_j=\eta_1$, the functions $w_j$ are thus coupled with the time-dependent weights $\mathrm{e}^{(\eta_j-\eta_1)t}$, which give rise to reflection. 
If condition~\eqref{eq:sr3} holds, $w$ is continuous at the vertex and the Kirchhoff rule~\eqref{eq:kirch2} becomes, at $x=0$,
\begin{equation}\label{eq:wkirchheat}
 \kappa_1^2\partial_x w_1-\kappa_2^2\partial_x w_2-\kappa_3^2\partial_x w_3 = \tfrac{1}{2}(v_1-v_2-v_3)\,w_1 .
\end{equation}
The right-hand side represents a source or sink at the vertex whose strength is proportional to the local value of $w$. 
A local term of this kind cannot be reproduced by the nonlocal TBC of the heat equation, so it has to vanish, which is condition~\eqref{eq:sr2}.
What remains is the heat equation on a star graph with the standard vertex
conditions, and this graph is transparent if and only if $\kappa_1=\kappa_2+\kappa_3$~\cite{Matrasulov2026}. 
In this picture condition~\eqref{eq:sr3} synchronizes the exponential time factors on the bonds, condition~\eqref{eq:sr2} removes the convective source at the vertex, and condition~\eqref{eq:sr1} is the transparency condition of the underlying heat graph.

The velocity sum rule also controls the $L^2$ balance at the vertex.
Multiplying Eq.~\eqref{eq:cdej} by $u_j$, integrating over the bonds and using Eq.~\eqref{eq:kirch2}, one finds that the vertex contributes the term
$\frac{1}{2}(v_1-v_2-v_3)\,u_1^2(0,t)$ to $\frac{1}{2}\frac{d}{dt} \sum_j \|u_j\|^2$,  where $\|\cdot\|$ is the $L^2$ norm on the respective bond.
This term vanishes under condition~\eqref{eq:sr2}. 
A transparent vertex, like any vertex that obeys the velocity sum rule, is thus neutral in the $L^2$ balance: 
it neither produces nor absorbs energy. 
The energy estimate of Ref.~\cite{EhrhardtThesis} for the convection--diffusion equation with TBCs then carries over to graphs whose bonds are truncated and closed by TBCs, which implies uniqueness and stability of the solution of the truncated graph problem.

\section{Numerical results}\label{sec:num}
We now compare the predictions of Sec.~\ref{sec:star} with numerical solutions on the star graph. 
As in Ref.~\cite{Matrasulov2026}, no nonlocal boundary operator has to be discretized. 
The vertex conditions~\eqref{eq:cont} and \eqref{eq:kirch} are imposed in their local form, and transparency, when it occurs, shows up as a property of the computed solution.
Each bond is truncated at $|x|=L=40$, where we set $u_j=0$.
$L$ is large enough for the solution to remain negligible at the outer ends up to the final time.

On each bond Eq.~\eqref{eq:cdej} is discretized by the Crank--Nicolson (CN) scheme with second-order central differences for both the diffusion and the convection term, i.e., by the $\theta$-scheme of Ref.~\cite{EhrhardtThesis} with $\theta=1/2$. 
The grid points are $x_i=(i-M)\Delta x$ on bond~1 and $x_i=i\Delta x$ on bonds~2 and 3, $i=0,\dots,M$ with $M=L/\Delta x$, and $u^n_{j,i}$ denotes the approximation of $u_j(x_i,t_n)$, $t_n=n\Delta t$. 
The \emph{cell P\'eclet number} $|v_j|\Delta x/\kappa_j^2$ stays below $0.4$ in all computations, so that the central discretization of the convection term does not produce spurious oscillations~\cite{EhrhardtThesis}.

At the vertex node the difference equations are replaced by the vertex conditions. Continuity is imposed as
\begin{equation}\label{eq:dcont}
 u^{n+1}_{1,M}=u^{n+1}_{2,0}=u^{n+1}_{3,0},
\end{equation}
and the Kirchhoff rule~\eqref{eq:kirch} is discretized with second-order one-sided differences,
\begin{align}
 \kappa_1^2\frac{3u^{n+1}_{1,M}-4u^{n+1}_{1,M-1}+u^{n+1}_{1,M-2}}{2\Delta x}-v_1u^{n+1}_{1,M}\qquad&\nonumber\\
 -\sum_{j=2,3}\Big[\kappa_j^2\frac{-3u^{n+1}_{j,0}+4u^{n+1}_{j,1}-u^{n+1}_{j,2}}{2\Delta x}-v_ju^{n+1}_{j,0}\Big]&=0.
 \label{eq:dkirch}
\end{align}
In this way the CN schemes on the three bonds are coupled into a single sparse linear system, which is solved by LU factorization at each time step.

\begin{figure}[t]
\centering
\includegraphics[width=\columnwidth]{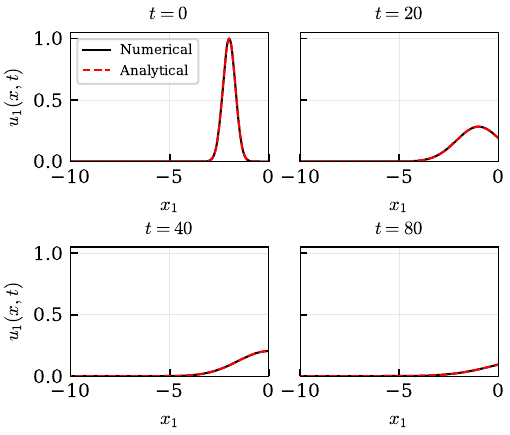}
\caption{Numerical and analytical concentration profiles on bond~1, $x\in[-L,0]$, at $t=0$, 20, 40 and 80 for the transparent vertex of case (A) (parameters of Fig.~\ref{fig:evoA}). Solid black curves: numerical CN solution; dashed red curves: free-line solution~\eqref{eq:free}.}
\label{fig:cmpA}
\end{figure}

\begin{figure}[t]
\centering
\includegraphics[width=\columnwidth]{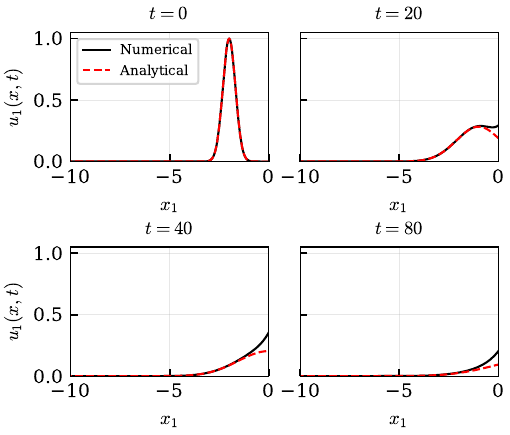}
\caption{Same as Fig.~\ref{fig:cmpA} when the sum rules are violated, case (B) (parameters of Fig.~\ref{fig:evoB}).
The dashed red curves show the free-line solution~\eqref{eq:free} with $\kappa=0.169$ and $v=0.05$.}
\label{fig:cmpB}
\end{figure}

Unless stated otherwise, $\Delta x=0.05$ and $\Delta t=0.005$. The initial condition on the incoming bond is the Gaussian pulse~\eqref{eq:gauss} with $u_0=1$, $x_0=-2$ and $\sigma^2=0.1$, i.e., $u_1(x,0)=\mathrm{e}^{-(x+2)^2/0.2}$, which is negligibly small at the vertex, and $u_2(x,0)=u_3(x,0)=0$ on the outgoing bonds. 
The incoming bond has $\kappa_1=0.169$, $v_1=0.05$ and $c_1=0$, and we consider three choices of the outgoing bonds.

(A) Transparent vertex: $\kappa_2=0.089$, $\kappa_3=0.08$, $v_j=\beta\kappa_j$ with $\beta=0.05/0.169$ (i.e., $v_2\approx0.0263$ and $v_3\approx0.0237$), and $c_2=c_3=0$.
Then $\kappa_1=\kappa_2+\kappa_3$, $v_1=v_2+v_3$, and
$\eta_j=\beta^2/4\approx0.0219$ on all bonds.

(B) Broken sum rules: $\kappa_2=0.045$, $\kappa_3=0.04$, $v_j=\beta\kappa_j$ and $c_2=c_3=0$. The rates $\eta_j$ are still equal, but Eqs.~\eqref{eq:sr1} and \eqref{eq:sr2} are violated, with $r_\infty\approx0.33$.

(C) Broken rate condition: the parameters of case (A), but with the decay rates $c_2=c_3=0.05$ on the outgoing bonds.
Both sum rules hold, whereas Eq.~\eqref{eq:sr3} is violated.

\begin{figure*}[t]
\centering
\includegraphics[width=0.85\textwidth]{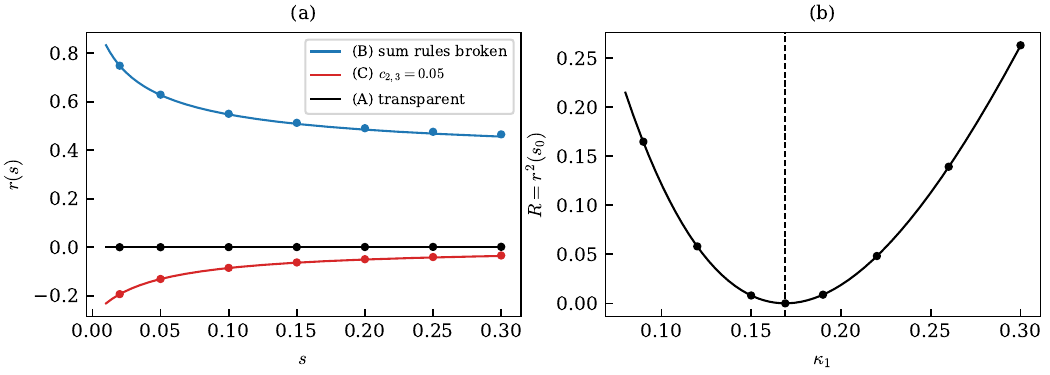}
\caption{(a) Reflection coefficient $r(s)$ of the vertex as a function of the Laplace variable $s$ for the cases (A), (B) and (C). 
Solid lines: Eq.~\eqref{eq:r}; dots: $r(s)$ extracted from the numerical vertex values by means of Eq.~\eqref{eq:vertexratio}.
(b) $R=r^2(s_0)$ at $s_0=0.05$ as a function of $\kappa_1$ for fixed $\kappa_2=0.089$,
$\kappa_3=0.08$, $v_j=\beta\kappa_j$ and $c_j=0$. Solid line: Eq.~\eqref{eq:r}; dots: numerical values. 
The dashed line marks the sum rule $\kappa_1=\kappa_2+\kappa_3=0.169$.}
\label{fig:refl}
\end{figure*}

Figure~\ref{fig:evoA} shows the evolution of the concentration in the transparent case (A). 
The pulse drifts toward the vertex while it spreads, and it divides between bonds~2 and 3 without any visible backflow.
Figure~\ref{fig:evoB} shows the same pulse in case (B).
Bond~1 and the initial data are the same in the two figures, so that all differences are caused by the vertex: part of the pulse is reflected ($r_\infty>0$), more mass stays on bond~1 near the vertex, and less mass enters the outgoing bonds. 
We note that in both cases the total flux at the vertex vanishes, since this follows from the Kirchhoff rule~\eqref{eq:kirch} imposed at the vertex whether or not the conditions~\eqref{eq:sumrules} are satisfied.
Violating the transparency conditions, therefore, does not affect the conservation of mass; it changes the transmission properties of the vertex.

A quantitative test is provided by Figs.~\ref{fig:cmpA} and \ref{fig:cmpB}, where the numerical solution on bond~1 is compared with the free-line solution~\eqref{eq:free}. 
In case (A) the two differ by at most $2.1\times10^{-4}$ at the times shown.
This difference is a discretization error.
For $\Delta x=0.1$, $0.05$ and $0.025$, with $\Delta t$ reduced in proportion to $(\Delta x)^2$, it amounts to $7.3\times10^{-4}$, $2.1\times10^{-4}$ and $5.7\times10^{-5}$, in agreement with the second-order accuracy of the scheme. 
In case (B) the profiles coincide until the pulse reaches the vertex and separate afterwards, with a maximal deviation of $0.15$. 
The difference is the reflected component $B(s)\,\mathrm{e}^{\mu_1^+x}$ of Eq.~\eqref{eq:AB}. 
In case (C) the deviation is smaller, about $0.04$ at the times shown.
Here both sum rules are satisfied, and the reflection is entirely due to the different damping rates of the memory kernels on the incoming and outgoing bonds. Condition~\eqref{eq:sr3} therefore cannot be dispensed with.

Finally, Fig.~\ref{fig:refl} tests the reflection coefficient~\eqref{eq:r}.
Because $r$ depends on $s$, we compute the Laplace transforms of the numerical vertex value $u_1(0,t)$ and of the corresponding free-line value over the interval $0\le t\le 200$ and determine $r(s)$ from Eq.~\eqref{eq:vertexratio}.
The free-line values are computed with the same scheme on the same grid (here $\Delta x=0.025$ and $\Delta t=0.00125$), so that the discretization errors largely
cancel. 
Figure~\ref{fig:refl}(a) shows that the numerical values agree with Eq.~\eqref{eq:r} to within $3\times10^{-3}$ for $s\le0.1$ and to within $10^{-2}$ for $s\le0.3$.
In case (A) the numerical reflection coefficient is smaller than $2\times10^{-3}$ throughout. 
In case (B) it decreases from about $0.75$ at the smallest values of $s$ considered toward $r_\infty\approx0.33$. 
In case (C) it is negative, because the decay on the outgoing bonds draws mass out of bond~1, and it tends to zero for large $s$, since the decay is not felt at short times.
Figure~\ref{fig:refl}(b) shows the quantity $R=r^2(s_0)$, a nonnegative measure of the reflection, at $s_0=0.05$ as a function of $\kappa_1$ for fixed outgoing bonds. 
The numerical values agree with Eq.~\eqref{eq:r} to within $10^{-3}$, and $R$ vanishes at $\kappa_1=\kappa_2+\kappa_3$.

\section{Summary and discussion}\label{sec:summary}
We have extended the concept of transparent vertices to the convection--diffusion--reaction equation on metric graphs.
For a star graph with continuity and flux conservation at the vertex, the signal on the incoming bond evolves as it would on an infinite line if and only if three conditions hold: the sum rule $\kappa_1=\kappa_2+\kappa_3$ for the square roots of the diffusivities, the sum rule $v_1=v_2+v_3$ for the convection velocities, and the equality of the rates $\eta_j = v_j^2/(4\kappa_j^2)+c_j$ on all bonds. 
The first condition is known from the heat equation. 
The second condition is the continuity equation of an incompressible carrier flow and is thus automatically satisfied  in a flow network. 
The third condition is novel and reflects the exponential damping of the memory kernel in the TBC of the convection--diffusion equation.
In the absence of reactions, the velocities must be proportional to the square roots of the diffusivities, and decay terms can relax this requirement only if the incoming bond itself is reactive.

A vertex that violates these conditions has a reflection coefficient that, unlike that of the heat equation, depends on the Laplace variable. 
Initially, it is determined by the mismatch of the diffusivities alone; however, the mismatch of the velocities and damping rates become important later.
We have also presented the transparency conditions for weighted vertex conditions on star graphs with an arbitrary number of bonds, as well as for trees.
We have traced the three conditions back to the heat equation via an exponential substitution and demonstrated that a transparent vertex does not contribute to the $L^2$ balance. 
The numerical solutions align with these findings. 
When the conditions are satisfied, the solution on the incoming bond coincides with the free-line solution up to a second-order discretization error.
When any one of the conditions is violated, a reflection is observed whose coefficient agrees with the analytical prediction.

These conditions can be interpreted as design rules for junctions in microfluidic and other transport networks, where the backflow of solutes or heat must be prevented. 
For channels with different cross sections, the conditions involve the product of the cross sections, the square root of the diffusivity, and the velocity (see Eq.~\eqref{eq:areas}.
In the simplest case of equal diffusivities and decay rates, a junction is transparent if it preserves the total cross-section and flow velocity. 
Possible extensions include coefficients that vary near the vertex, graphs with loops, and a discrete transparent vertex condition for the fully discretized problem, similar to the discrete TBCs in Refs.~\cite{EhrhardtThesis, Ehrhardt1997}.

\begin{acknowledgments}
J.M. thanks the German Academic Exchange Service (DAAD) for a scholarship under the programme ``Research Grants in Germany, 2026'' (Programme ID No.~57812126), which supported his short-term research stay at the University of Wuppertal.
\end{acknowledgments}


\end{document}